\documentclass[11pt,a4paper]{article}
\usepackage[T1]{fontenc}
\usepackage[utf8]{inputenc}
\usepackage{lmodern}
\usepackage[margin=30mm]{geometry}
\usepackage{amsmath,amssymb,amsthm}
\usepackage{booktabs,tabularx}
\usepackage{microtype}
\usepackage[hidelinks]{hyperref}
\hypersetup{pdftitle={Totally equimodular matrices: a single excluded minor},
  pdfauthor={Roland Grappe and Mathieu Vall\'ee}}

\newtheorem{theorem}{Theorem}[section]
\newtheorem{lemma}[theorem]{Lemma}

\newtheorem{corollary}[theorem]{Corollary}
\theoremstyle{definition}
\newcommand{\F}{\mathbb F}

\newcommand{\M}{\mathcal M}
\newcommand{\five}{U_{2,5}}

\title{Totally equimodular matrices: a single excluded minor}
\author{
Roland Grappe\textsuperscript{a,*}
\qquad Mathieu Vall\'ee\textsuperscript{b}\\[8pt]
{\small\textsuperscript{a} Université Paris Dauphine-PSL,
LAMSADE, CNRS UMR 7243,}\\
{\small Place du Maréchal de Lattre de Tassigny,
75775 Paris Cedex 16, France}\\[4pt]
{\small\textsuperscript{b} Max Planck Institute for Mathematics
in the Sciences,}\\
{\small Inselstraße 22, 04103 Leipzig, Germany}\\[8pt]
{\small\textsuperscript{*} Corresponding author.
\texttt{roland.grappe@lamsade.dauphine.fr}}
}
\date{}

\begin{document}
\maketitle

\begin{abstract}
A matrix is totally equimodular if, for each set of \(k\) independent rows, all nonzero \(k\times k\) minors on those rows have the same absolute value. We give two analogues of Tutte’s excluded-minor characterization of total unimodularity. First, a \(0,\pm1\)-matrix \(A\) is totally equimodular if and only if the ternary row matroid obtained by adjoining the identity rows to \(A\) has no four-point line minor using exactly three of those rows. We then construct a matroid over \(\mathbb F_5\) that has no five-point line minor if and only if \(A\) is totally equimodular. Thus, the Minor-Recognition Conjecture would imply polynomial-time recognition of total equimodularity.
\end{abstract}

\section{Introduction}

A matrix is \emph{totally unimodular} (TU) if each square minor is \(0,\pm1\).
A full row rank matrix is \emph{equimodular} if its nonzero maximal
minors have the same absolute value. A matrix is \emph{totally equimodular} (TE)
if every independent set of its rows is equimodular.

The parallels between TU and TE begin with box-total dual integrality: TE matrices play the same role for box-TDI polyhedra~\cite[Corollary~8]{CGR}
that TU matrices play for box-TDI systems~\cite[Theorem~2]{HoffmanKruskal}, \cite[p.~318]{Schrijver}.
The edge-vertex
incidence matrix of a graph is TU precisely when the graph is bipartite,
and it is TE for every graph~\cite[Theorem~9]{CGLPW}. Camion showed that
any two TU signings of a \(0,1\)-matrix agree up to row and column sign
changes~\cite{Camion}. For TE signings of a matrix with distinct row
supports, the same uniqueness holds once the row matroid is
fixed~\cite{Signings}. 

A parallel with Tutte's characterization of total unimodularity
by an excluded matroid minor was missing. We give two such
characterizations of total equimodularity.

\medskip

Let \(A\) be an \(m\times n\) matrix with entries in \(\{0,\pm1\}\).
Denote by \(N_q(A)\) the row matroid of
\(\left[\begin{smallmatrix}I_n\\A\end{smallmatrix}\right]\) over \(\F_q\)
for a prime \(q\), and by \(I\) the basis formed by the displayed identity
rows. By Tutte's characterization of binary matroids~\cite{Truemper,Tutte},
\(A\) is TU if and only if \(N_3(A)\) has no \(U_{2,4}\)-minor.

What if we prescribe how many of the four surviving labels belong to
\(I\)? Table~\ref{tab:identity} gives the five classes over \(\F_3\).
Transposing \(A\) reverses their order.

\begin{table}[!ht]
\centering
\small
\renewcommand{\tabularxcolumn}[1]{m{#1}}
\begin{tabularx}{\linewidth}{@{}>{\centering\arraybackslash}X c c c >{\centering\arraybackslash}X@{}}
\toprule
\(k=0\) & \(k=1\) & \(k=2\) & \(k=3\) & \(k=4\) \\
\midrule
Every column restriction of \(A\) has a regular row matroid
 & \(A^{\top}\) is TE & \(A\) is TU & \(A\) is TE
 & Every row restriction of \(A\) has a regular column matroid \\
\bottomrule
\end{tabularx}
\caption{Excluding a \(U_{2,4}\)-minor of \(N_3(A)\) using exactly
\(k\) identity rows over \(\mathbb F_3\).}
\label{tab:identity}
\end{table}

It suffices to consider \(0,\pm1\)-matrices, since every nonzero row
of a TE matrix is a scalar multiple of a \(0,\pm1\)-row and row
scaling preserves total equimodularity.

\begin{theorem}\label{thm:marked-line}
 A matrix \(A\in\{0,\pm1\}^{m\times n}\) is totally equimodular if
 and only if \(N_3(A)\) has no \(U_{2,4}\)-minor using
 exactly three elements of \(I\).
\end{theorem}

The basis matters even on five elements. Consider the two-row matrices
with first row \((1,1,1)\) and second row \((1,-1,0)\) or \((1,1,-1)\).
The first matrix has maximal minors of absolute values one and two, so it is not TE.
The second is TE. Adjoining the identity rows to either gives a simple
ternary matroid of rank three with five elements and a unique triangle,
so the two matroids are isomorphic. The triangle contains two identity
rows in the first case and one in the second. Contracting the row
\((1,1,1)\) of the first matrix, which lies outside the triangle, gives a
\(U_{2,4}\)-minor using all three identity rows.

\medskip

Our second characterization uses an ordinary minor in a larger matroid.
Write
\(M_q(D)\) for the row matroid of an integer matrix \(D\) over \(\F_q\).
For each pair of coordinate rows \(e_i,e_j\), adjoin their sum and
difference to \(\left[\begin{smallmatrix}I_n\\A\end{smallmatrix}\right]\)
and form the disjoint direct sum
\begin{equation}\label{eq:construction}
 H_{ij}=
 \begin{bmatrix} I_n\\ A\\ e_i+e_j\\ e_i-e_j\end{bmatrix}
 \quad(1\leq i<j\leq n),
 \qquad
 \M(A)=\bigoplus_{1\leq i<j\leq n}M_5(H_{ij}).
\end{equation}
Rows in different summands have distinct labels. We also write \(H_{ji}\)
for \(H_{ij}\), since reversing the order only changes the sign of the
last row.

Table~\ref{tab:overview} places the resulting characterization alongside
the ordinary minor tests for total unimodularity and dyadic
representability. A matroid is dyadic if it admits a rational
representation in which every nonzero square minor is a signed power
of two. For a matroid representable over \(\F_5\), this is equivalent to
ternary representability~\cite{Whittle}. Of the excluded minors for
ternarity~\cite{Bixby,SeymourTernary}, only \(U_{2,5}\) and \(U_{3,5}\)
are representable over \(\F_5\).

\begin{table}[!ht]
\centering
\small
\renewcommand{\arraystretch}{1.2}
\begin{tabular*}{\linewidth}{@{}l@{\extracolsep{\fill}}lll@{}}
\toprule
Property & Matroid & Excluded minor(s) & Recognition \\
\midrule
\(A\) is TU & \(N_3(A)\) & \(U_{2,4}\)~\cite{Tutte} & Polynomial~\cite{Seymour} \\
\(A\) is TE & \(\M(A)\) & \(U_{2,5}\) & Open \\
\(N_5(A)\) is dyadic & \(N_5(A)\) & \(U_{2,5},\,U_{3,5}\)~\cite{Bixby,SeymourTernary,Whittle} & Open \\
\bottomrule
\end{tabular*}
\caption{Minor tests for total unimodularity and total equimodularity
of \(A\), and for dyadic representability of \(N_5(A)\).}
\label{tab:overview}
\end{table}

\begin{theorem}\label{thm:main}
 A matrix \(A\in\{0,\pm1\}^{m\times n}\) is totally equimodular if
 and only if \(\M(A)\) has no \(\five\)-minor.
\end{theorem}

Chervet, Grappe, and Robert~\cite{CGR} asked whether TE matrices can be
recognized in polynomial time. Grappe and Vall\'ee~\cite{GV} gave such
an algorithm for matrices of full row rank. Our construction
reduces the general question to the \((\F_5,\five)\) case of the
Minor-Recognition Conjecture of Geelen, Gerards, and Whittle~\cite{GGW}.
The conjecture asks for a polynomial-time algorithm to detect any fixed
minor in matroids explicitly represented over a fixed finite field.

\section{The four-point line and the identity basis}\label{sec:marked}

To contract a row \(u\) in a row representation, choose a nonzero entry
\(u_h\) and use it as a pivot. Subtract \((x_h/u_h)u\) from each other
row \(x\) to clear column \(h\), then delete row \(u\) and column \(h\).
This operation is called a \emph{trim} in~\cite{CGV}. Each coordinate
unit other than \(e_h\) is still a coordinate unit after the trim.

A matrix is \emph{essentially \(0,\pm1\)} if scaling its rows by
nonzero factors gives a matrix with entries in \(\{0,\pm1\}\). By the pivot characterization of Chervet,
Grappe, and Vall\'ee~\cite{CGV}, a matrix of full row rank is TE if and only if every
sequence of Gaussian pivots and trims yields an essentially
\(0,\pm1\)-matrix. We prove Theorem~\ref{thm:marked-line} more generally with \(N_3(A)\)
replaced by the row matroid \(N\) of
\(\left[\begin{smallmatrix}I_n\\A\end{smallmatrix}\right]\)
over any field of characteristic different from two.

\begin{proof}[Proof of Theorem~\ref{thm:marked-line}]
Suppose first that \(A\) is not TE. Keep a non-equimodular set of
linearly independent rows and delete the other rows of \(A\).
As long as the rows are normalized, the trim criterion
of Chervet, Grappe, and Vallée~\cite{CGV} gives a trim that preserves
non-equimodularity. The resulting entries lie in \(\{0,\pm1,\pm2\}\). Divide by two each row whose nonzero entries all have absolute value two.
Each trim removes a row, and a single normalized row is equimodular.
Hence some trim produces a row containing entries of absolute values
one and two.

Consider the two rows involved in the first such trim. Change their
signs so that both entries in the pivot column \(h\) are one.
Subtracting the two rows produces an entry of absolute value two in
some column \(i\) and an entry of absolute value one in some column
\(j\). Their entries in \(i\) therefore have opposite signs, and exactly
one of their entries in \(j\) is nonzero. Up to row order and column
signs, the two rows on \(h,i,j\) are
\begin{equation}\label{eq:marked-pivot}
              u=(1,1,1),\qquad v=(1,-1,0).
\end{equation}
Perform the preceding trims on the same row labels in \(N\), then contract the surviving
coordinate units outside \(h,i,j\). The three original units
\(e_h,e_i,e_j\) still give the three coordinate axes. Now contract
\(u\) using column \(h\). The images of \(e_i,e_j,e_h,v\) have respective
directions
\begin{equation}\label{eq:four-directions}
             (1,0),\quad(0,1),\quad(1,1),\quad(2,1).
\end{equation}
These are distinct in every characteristic other than two. The four
labels therefore give the required minor.

Conversely, suppose that \(A\) is TE and a four-point line minor
contains three identity rows \(T\) and a fourth row \(w\). There is an
independent set \(K\) of \(n-2\) rows disjoint from the line such that
every pair of its four points completes \(K\) to a basis. Indeed, after
contracting a basis of the contracted set, extend a basis of the line
to an ambient basis and contract the added elements. The six resulting
basis determinants are nonzero over the given field and hence over
\(\mathbb R\). We may therefore work over \(\mathbb R\).

Since \(K\cup T\) spans, extend \(T\) to a basis with \(n-3\) rows of
\(K\). Denote the remaining row of \(K\) by \(u\). Contract these \(n-3\) rows by pivoting outside the three
coordinates of \(T\). This is possible since the submatrix on the
complementary columns is nonsingular. The rows of \(T\) remain the
three coordinate units. The augmented matrix \(\begin{bmatrix}I_n\\ A\end{bmatrix}\) is TE by expansion along identity rows. Since \(K\cup\{w\}\) is independent, the pivot characterization applies to these rows and allows us to normalize \(u\) and \(w\) to \(0,\pm1\) rows.

Contracting \(u\) leaves the three axes pairwise independent, so every
entry of \(u\) is nonzero. Change column signs to obtain \(u=(1,1,1)\).
If two entries of \(w\) agree, then subtracting their common value
times \(u\) leaves \(w\) supported on the third axis, which contradicts
the four-point line. Thus the entries of \(w\) are pairwise distinct.
Up to a permutation they are \((1,-1,0)\). Pivoting on the first entry
of \(u\) now gives \((-2,-1)\) in \(w\), contrary to the pivot
characterization.
\end{proof}

The converse also allows \(w\in I\). Thus \(A\) is TE if and only if
every four-point line minor of \(N\) uses at most two elements of \(I\). By Seymour's
theorem on triples in a four-point line minor~\cite{SeymourFourPoint},
\(A\) is TE if and only if no three-element subset of \(I\) is the
intersection of a circuit and a cocircuit of \(N\).

\begin{proof}[Proof of Table~\ref{tab:identity}]
Duality exchanges \(k\) and \(4-k\), since \(N_3(A)^*\) is represented
by \([-A\mid I_m]\) on columns and \(U_{2,4}\) is self-dual.
Theorem~\ref{thm:marked-line} gives \(k=3\), leaving \(k=0,2\).

For \(k=0\), delete or contract all identity rows first. Contracting
a unit drops its column, so the remaining matroids are exactly the row
matroids of the column restrictions of \(A\). A ternary matroid has no
\(U_{2,4}\)-minor if and only if it is regular~\cite{Tutte,Truemper}.

For \(k=2\), a TU matrix gives a binary matroid. Otherwise isolate a
square submatrix with determinant of absolute value greater than one by
deleting rows of \(A\) and contracting coordinate units. Trimming at an
entry \(\pm1\) preserves the absolute determinant, so some trim must
first produce an entry \(\pm2\). Just before that trim, the corresponding
two rows and columns form a \(2\times2\) matrix of determinant \(\pm2\).
Contract the other surviving units. The two rows now give the diagonals
and the two original units give the axes of a four-point line over \(\F_3\).
\end{proof}

\section{The five-point line}\label{sec:five}

The nonzero square minors of a \(0,\pm1\) TE matrix are signed powers
of two~\cite{CGV}. We apply this fact to the summands
of~\eqref{eq:construction}.

\begin{lemma}\label{lem:ternary}
 If \(A\) is TE, then \(M_3(H_{ij})=M_5(H_{ij})\) as labeled matroids
 for every pair \(i,j\).
\end{lemma}

\begin{proof}
Expand any square minor of \(H_{ij}\) successively along the rows outside \(A\). There are at most two nonzero terms, since the two added rows have the same two-element support. Up to sign, these terms are minors on the same rows of \(A\), so they have the same absolute value, a power of two. Thus every nonzero minor of \(H_{ij}\) is a signed power of two and survives over both fields.
\end{proof}

\begin{proof}[Proof of Theorem~\ref{thm:main}]
If \(A\) is TE, then Lemma~\ref{lem:ternary} gives a ternary
representation of each summand, and hence of \(\M(A)\). A ternary line
contains at most four points, so \(\M(A)\) has no \(\five\)-minor.

If \(A\) is not TE, then take \(h,i,j,u,v\) from~\eqref{eq:marked-pivot}
and perform the same contractions, including that of \(u\), in
\(M_5(H_{ij})\). The original units \(e_i,e_j\) map to the two coordinate units up
to signs. By linearity, the added rows give the two diagonal directions \((1,1),(1,-1)\), possibly interchanged. The row
\(v\) gives \((2,1)\) by~\eqref{eq:four-directions}. Over \(\F_5\) this
direction is distinct from both axes and both diagonals. These five
rows give a \(\five\)-minor in the summand, and hence in \(\M(A)\).
\end{proof}

The same proof works over every prime field of order at least five.
The nonzero minors in Lemma~\ref{lem:ternary} survive in that field,
and \((2,1)\) still gives a fifth direction.

The coordinate pairs in~\eqref{eq:construction} must be kept separate.
For example, let \(A\) be the TU matrix with single row \(a=(1,1,1)\) and
adjoin all the rows \(e_i\pm e_j\) to \(N_5(A)\) at once. Contracting
\(a\) gives \(e_3=-e_1-e_2\). The images of
\(e_1,e_2,e_3,e_1-e_2,e_1-e_3\) now have directions
\((1,0),(0,1),(1,1),(1,-1),(2,1)\), giving a five-point line.

\medskip

At the level of matrices, \(\mathrm{TU}\subsetneq\mathrm{TE}
\subsetneq\mathrm{Dyadic}\), where a \(0,\pm1\)-matrix is dyadic if
its nonzero square minors are signed powers of two~\cite{CGV}.
The matrix with rows \((1,1),(1,-1)\) is TE and has determinant \(-2\).
The dyadic matrix in~\eqref{eq:marked-pivot} has maximal minors of
absolute values one and two.

The four distinguished rows in each summand also give a characterization
of total equimodularity in terms of hyperplanes.
Recall that a \emph{flat} of a matroid is a subset closed under span, and
a \emph{hyperplane} is a maximal proper flat.

\begin{corollary}\label{cor:hyperplane}
 Let \(L_{ij}\) be the four labeled rows \(e_i,e_j,e_i+e_j,e_i-e_j\)
 of \(H_{ij}\).
 The following conditions on a \(0,\pm1\)-matrix \(A\) are equivalent.
 \begin{enumerate}
 \item \(A\) is TE.
 \item \(M_5(H_{ij})\) is ternary for every \(i<j\).
 \item Every hyperplane of \(M_5(H_{ij})\) meets \(L_{ij}\), for
       every \(i<j\).
 \item Every hyperplane of \(N_5(A)\) has a normal vector in \(\F_5^n\)
       proportional over \(\F_5\) to a vector in \(\{0,\pm1\}^n\).
 \end{enumerate}
\end{corollary}

\begin{proof}
Lemma~\ref{lem:ternary} gives the second condition from the first.
In a ternary representation the four labeled elements exhaust the
projective line they span. Every ambient hyperplane meets their
two-dimensional vector space in dimension at least one. This gives
the third condition. If \(A\) is not TE, then the proof of
Theorem~\ref{thm:main} contracts an independent set \(K\) of \(n-2\)
rows in \(H_{ij}\) and leaves \(v\) on a fifth point. The closure of
\(K\cup\{v\}\) is therefore a hyperplane disjoint from \(L_{ij}\).

For the equivalence between the third and fourth conditions, note that
since \(I_n\) spans \(\F_5^n\), the span of each hyperplane of
\(N_5(A)\) or \(M_5(H_{ij})\) is the orthogonal complement of a nonzero
normal vector \(z\in\F_5^n\), unique up to scaling. A hyperplane of
\(M_5(H_{ij})\) missing \(L_{ij}\) contains neither added row. Its span is
therefore generated by rows of
\(\left[\begin{smallmatrix}I_n\\A\end{smallmatrix}\right]\), and its
normal \(z\) satisfies
\(z_i z_j(z_i+z_j)(z_i-z_j)\ne0\). Conversely, a hyperplane of
\(N_5(A)\) with such a normal gives a hyperplane of \(M_5(H_{ij})\)
missing \(L_{ij}\). Such a pair \(i,j\) exists precisely when the
nonzero entries of \(z\) do not all agree up to sign.
\end{proof}

In the simplification of \(M_5(H_{ij})\), the four distinguished
points form a flat. Indeed, any \(0,\pm1\)-row supported on \(i,j\) and
representing a point is parallel to one of them. A line is modular
exactly when it meets every hyperplane~\cite[Corollary~6.9.3]{Oxley}.
Thus \(A\) is TE if and only if every prescribed line is modular in
its summand. Kapadia~\cite{Kapadia} studied the structure of
\(3\)-connected matroids containing a modular four-point line.

\section{Consequences for recognition}\label{sec:recognition}

By Theorem~\ref{thm:marked-line}, a polynomial-time test for the marked
four-point line minor in a ternary matroid would give a polynomial-time test for total
equimodularity, and conversely.

To detect the marked minor in a rank-\(r\) matroid on \(s\) elements,
there are only \(\binom r3(s-r)\) choices for the four surviving labels \(Q\).
For each \(Q\), however, one must find a single set \(K\) of \(r-2\)
elements outside \(Q\) that completes every pair in \(Q\) to a basis.
Six rank tests verify a given \(K\), but the \(\binom{s-4}{r-2}\)
choices for \(K\) can be exponential in \(s\).

\medskip

The five-point construction reduces recognition to an ordinary minor test.

\begin{corollary}\label{cor:complexity}
 \emergencystretch=2em
 The \((\F_5,\five)\) case of the Minor-Recognition Conjecture implies
 a \mbox{polynomial-time} algorithm for recognizing rational TE matrices.
\end{corollary}

\begin{proof}
If some row has two nonzero entries of different absolute values, then
\(A\) is not TE. Otherwise, construct \(\M(A)\)
after normalization and test it for a \(\five\)-minor. The construction
has polynomial size and takes polynomial time, so the result follows
from Theorem~\ref{thm:main}.
\end{proof}

For bounded branch-width, both characterizations give polynomial-time
algorithms. We measure branch-width using the connectivity function
\(\lambda(X)=r(X)+r(E\setminus X)-r(E)\).

\begin{corollary}\label{cor:width}
 Fix \(q\in\{3,5\}\) and \(b\). TE recognition is polynomial on
 \(0,\pm1\)-inputs \(A\) for which \(N_q(A)\) has branch-width at most \(b\).
\end{corollary}

\begin{proof}
Over \(\F_3\), the existence of a four-point line minor using exactly
three elements of the given basis \(I\) is expressible in monadic
second-order logic with \(I\) as a unary predicate. Hlin\v{e}n\'y's
bounded branch-width algorithm~\cite{Hlineny} therefore applies to
Theorem~\ref{thm:marked-line}.
Over \(\F_5\), adding a row raises branch-width by at most one, as seen
by attaching a leaf to a subdivided edge of a branch decomposition.
If \(N_5(A)\) has width at most \(b\), then each \(M_5(H_{ij})\) has
width at most \(b+2\), and the fixed-minor algorithm~\cite{Hlineny,Oxley}
applies to Theorem~\ref{thm:main}.
\end{proof}

In particular, TE recognition is polynomial when the bipartite graph
\(G\) of the nonzero entries of \(A\) has bounded tree-width. Indeed,
across a partition of the row and column labels, \(\lambda\) for
\(N_3(A)\) is the sum of the ranks of the two opposite off-diagonal
blocks of \(A\). Each rank is at most the matching number of its
support, and the two supports are vertex-disjoint. Thus the
branch-width is at most the maximum matching width of \(G\), which is
at most its tree-width plus one~\cite{JST}.

\section*{Use of generative AI}

Starting from the authors' observation that minimal non-unimodular
totally equimodular row sets can be viewed as real-independent binary
circuits, they asked OpenAI's ChatGPT to investigate
incremental recognition and small obstructions, and to test candidate
constructions on small instances. ChatGPT suggested the five-point line
as the ordinary excluded minor. The authors then developed the parallel with total
unimodularity by tracking how many identity rows survive in a four-point
line minor.
ChatGPT also helped check the arguments and draft the manuscript.
The authors are responsible for
verifying the proofs and for the final text.

\end{document}